%% file: main.tex
\documentclass[11pt]{amsart}
\usepackage[margin=1.15in]{geometry}
\usepackage[T1]{fontenc}
\usepackage{lmodern}
\usepackage[expansion=false]{microtype}
\usepackage{amsmath,amssymb,amsthm,mathtools}
\usepackage{graphicx,booktabs,array,longtable}
\usepackage{xcolor}
\usepackage[colorlinks=true,linkcolor=blue!50!black,citecolor=blue!50!black,urlcolor=blue!50!black]{hyperref}

\newtheorem{theorem}{Theorem}[section]
\newtheorem{lemma}[theorem]{Lemma}

\newtheorem{corollary}[theorem]{Corollary}
\theoremstyle{definition}
\newtheorem{definition}[theorem]{Definition}
\theoremstyle{remark}

\numberwithin{equation}{section}

\newcommand{\R}{\mathbb R}

\newcommand{\norm}[1]{\left\lVert#1\right\rVert}

\newcommand{\ip}[2]{\left\langle#1,#2\right\rangle}
\newcommand{\Dsix}{D_6}
\newcommand{\doi}[1]{\href{https://doi.org/#1}{doi:\nolinkurl{#1}}}

\begin{document}

\title[Growth and coexistence of hexagonal patches]{Growth and coexistence of localized hexagonal patches in the planar Swift--Hohenberg equation}

\author{Katherine Xie}
\address{University of California, Irvine, Irvine, CA, USA}
\email{kathex617@gmail.com}
\author{Jie Wu}
\address{University of California, Irvine, Irvine, CA, USA}
\email{jiew5@uci.edu}
\author{Xiaohui Xie}
\address{University of California, Irvine, Irvine, CA, USA}
\email{xhx@uci.edu}

\subjclass[2020]{35B32, 35B36, 35J61, 37G15, 65G40}
\keywords{Swift--Hohenberg equation, localized patterns, hexagons, homoclinic snaking, fold bifurcation, computer-assisted proof}

\date{\today}

\begin{abstract}
We construct a branch of stationary solutions of the Swift--Hohenberg
equation on $\mathbb{R}^2$ along which a localized hexagonal patch grows.
We fix the quadratic coefficient at $8/5$ and follow the branch through
two nondegenerate folds, a local minimum and a local maximum of the
parameter $r$ in the hexagonal symmetry class. We distinguish peaks by
the connected regions where the solution exceeds the height $2/5$.
Seven of these regions persist along the branch, one at the origin and
six at the vertices of a regular hexagon. For every
$r\in[-0.24686,-0.24684]$, the branch contains
two distinct patches. One stays below threshold in six prescribed outer
squares. The other has a separate peak above threshold in each square.
In the computer-assisted proof, a weighted integral of the field serves
as a coordinate through both folds. Pointwise error bounds locate the peaks.
\end{abstract}

\maketitle

%======================================================================
\section{Introduction}\label{sec:intro}

A localized hexagonal patch has a cluster of peaks arranged in a hexagonal
pattern. Away from the cluster, the field decays to zero in every
direction. How can two patches of different sizes occur at the same
parameter value? Numerical computations by Lloyd, Sandstede, Avitabile
and Champneys suggest an answer. As they followed a branch of stationary
patches, the parameter reversed direction several times and new cells
appeared near the edge of the patch~\cite{Lloyd2008}.

We study this growth in the quadratic--cubic Swift--Hohenberg equation
\begin{equation}\label{eq:sh}
 u_t=r u-(1+\Delta)^2u+b u^2-u^3,\qquad x\in\R^2.
\end{equation}
The parameter $r$ controls the stability of the background. At $u=0$
a Fourier mode with wave vector $\xi$ grows at rate $r-(1-|\xi|^2)^2$.
All modes decay for $r<0$, and those with $|\xi|=1$ become neutral at
$r=0$. Our patches lie on the stable background at $r<0$.

At $b=8/5$ we construct a branch with two folds. Following the branch,
we pass first through a local minimum of $r$ and then through a local
maximum. We track the shape of the patch using the set where $u>2/5$.
Throughout the branch, one connected component of this set
contains the origin and six others contain the vertices of a regular
hexagon. Farther along the branch, six outer regions that were below
threshold each enclose a peak above it. The two configurations occur
over a common interval of $r$ (Figure~\ref{fig:overview}).

\subsection{Main result}
We work with the stationary equation in the form
\begin{equation}\label{eq:F}
 F(u,\mu)=-(1+\Delta)^2u-\mu u+\tfrac85u^2-u^3=0,
 \qquad \mu=-r,\qquad b=\nu=\tfrac85.
\end{equation}
Thus a maximum of $\mu$ is a minimum of $r$. Let $\Dsix$ be the symmetry
group of the regular hexagon, generated by rotation through $\pi/3$ about
the origin and reflection in the horizontal axis. We look for solutions
in the space $H^4_{\Dsix}(\R^2)$ of $\Dsix$-invariant functions. At a
simple fold the linearized stationary equation has a one-dimensional
kernel in this space.

To describe the shape of a solution we fix the threshold $h=2/5$ and a
family of thirteen disjoint closed regions. These are a central square,
six inner octagons centered at the rotations of $(0,7)$, and six outer
squares centered at the rotations of $(25/2,0)$.
Section~\ref{fg:geometry} gives their dimensions.

\begin{definition}\label{def:regions}
A designated region $\Omega$ is \emph{occupied} by a continuous function
$u$ if $u>h$ at its center and $u<h$ on all of $\partial\Omega$. We call it
\emph{absent} if $u<h$ throughout $\Omega$.
\end{definition}

The component of $\{u>h\}$ containing the center of an occupied region
lies in its interior and contains a local maximum
(Lemma~\ref{fg:components}).

\begin{theorem}[Folds, outer peaks and coexistence]
\label{thm:main}
Under the arithmetic model of Section~\ref{sec:arithmetic}, equation
\eqref{eq:F} has a compact connected curve
$\mathcal C\subset H^4_{\Dsix}(\R^2)\times(0,\infty)$ of solutions $(u,\mu)$
with the following properties.
\begin{enumerate}
\item Every field $u$ on $\mathcal C$ is smooth and nonradial. It tends
to zero as $|x|\to\infty$, and for each field there is $\eta>0$ with
$e^{\eta|x|_1}u\in L^2(\R^2)$.
\item $\mathcal C$ contains two nondegenerate folds of opposite curvature,
both simple in the $\Dsix$ fixed space. The parameter $r$ has a local
minimum near $-0.32509457625$ at the first fold and a local maximum near
$-0.24180119178$ at the second.
\item The central region and the six inner regions are occupied
throughout $\mathcal C$. On a later subarc the six outer regions are
occupied as well, so those states have at least thirteen separated
superlevel components.
\item For every
\[
 r\in I_r:=\left[-\tfrac{12343}{50000},-\tfrac{12342}{50000}\right]
       =[-0.24686,-0.24684]
\]
the curve contains two distinct solutions $u_{\rm absent}$ and
$u_{\rm present}$ at that value of $r$. The first stays below threshold
throughout all six outer squares. The second occupies all six. They
satisfy $\|u_{\rm present}-u_{\rm absent}\|_\infty>0.06026$.
\end{enumerate}
\end{theorem}

\begin{figure}[t]
\centering
\includegraphics[width=\textwidth]{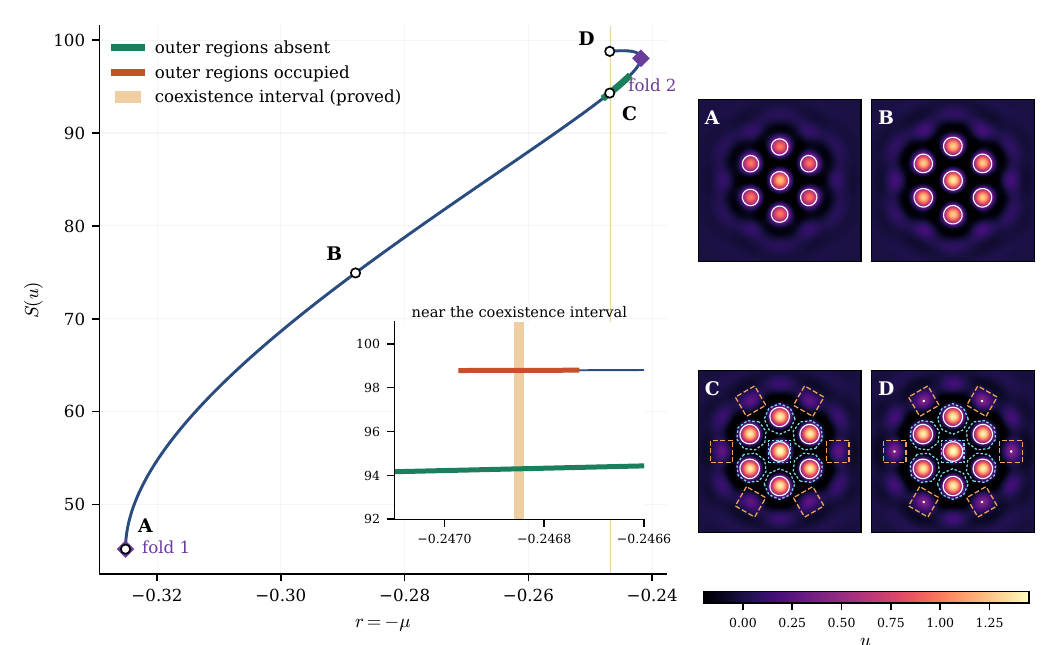}
\caption{The squared norm $S(u)$ along the branch at $b=8/5$, computed
from the approximate solutions. The inset shows the two subarcs above
the shaded interval $I_r$. Along the green subarc the field stays below
threshold in all six outer squares. Along the orange subarc it exceeds
threshold in each. The panels at right show the fields at A--D with the
$u=2/5$ contour in white. Panels C and D also show the prescribed regions.}
\label{fig:overview}
\end{figure}

Both folds and coexistence on the same interval $I_r$ persist for all
$b$ in an open neighborhood of $8/5$ (Corollary~\ref{cor:nearby-b}).
Figure~\ref{fig:overview} plots the squared $L^2$ norm
$S(u)=\int_{\R^2}u(x)^2\,dx$ against $r$.

\subsection{Proof strategy}
At a fold, $r$ reverses direction and can no longer serve as a local
coordinate. A weighted integral $\ell(u)$ of the field provides a
coordinate through both turns. We prescribe its value and solve for
the field and the parameter together. On each of $37$ intervals we
approximate this pair by a cubic polynomial in the new coordinate.
The approximate field is supported on a square. Estimates for the
Fourier modes on the square and for the Green kernel on the plane give
a contraction around each approximation.

The approximations respect the two coordinate reflections. Near the
second fold we average them over the symmetries of the hexagon and
bound the resulting change in both the field equation and the scalar
constraint. At each shared endpoint, local uniqueness shows that the
two neighboring approximations describe the same solution. A similar
argument places the two folds on this curve.

The contraction estimates also bound the pointwise error. A center
above threshold and an enclosing boundary below threshold trap a
superlevel component. To establish absence, we bound the field on the
entire square. Finally, the endpoint parameters of each of the two
subarcs bracket $I_r$. Continuity gives a solution of each shape at
every parameter in the interval.

\subsection{Related work}
In homoclinic snaking a branch of increasingly wide localized states
folds repeatedly within a bounded parameter interval. In one space
dimension, van den Berg, Duchesne and Lessard proved snaking for the
Swift--Hohenberg and Gray--Scott equations by constructing loops of
heteroclinic connections~\cite{Berg2025}. Blanco, Cadiot and Fassler
proved the existence of saddle-nodes of localized states in
one-dimensional activator--inhibitor systems~\cite{BlancoCadiotFassler2026}.

For the planar Swift--Hohenberg equation, Cadiot, Lessard and Nave
constructed nonradial localized states and families of periodic states
that converge to them as the period increases~\cite{Cadiot2025}.
Subsequent work established dihedral symmetry for individual localized
states~\cite{BlancoCadiot2026}, analyzed the stability of selected
localized states~\cite{CadiotStability2025}, and continued branches of
spatially periodic patterns~\cite{Blanco2026}. Hill, Lloyd and Turner
constructed global branches of localized solutions in the presence of a
compact spatial heterogeneity~\cite{HillLloydTurner2026}. Our curve
follows localized solutions of the homogeneous equation as $r$ varies.

Finite angular expansions and formal radial amplitude equations describe
dihedral patterns near onset~\cite{HillBramburgerLloyd2023,HillBramburgerLloyd2024,HillLloyd2025}.
At the scale of an interface, van den Berg and coauthors constructed
stationary roll--hexagon connections in amplitude
equations~\cite{BergHexRoll2015}. Hilder and Jansen proved the existence
of slow fronts through which stripes or hexagons invade a homogeneous
state~\cite{HilderJansen2026}. Bramburger, Hill and Lloyd survey the
broader theory of localized patterns~\cite{Review2026}.

%======================================================================
\section{Continuation on the plane}\label{sec:framework}
\input{framework}

%======================================================================
\input{body}

%======================================================================
\input{reproduction}

%======================================================================
\section{Discussion}\label{sec:discussion}
Between the two subarcs in Theorem~\ref{thm:main}, the field at
$(25/2,0)$ crosses the threshold $2/5$. By hexagonal symmetry all six
outer centers cross at the same value of the branch coordinate $\tau$. Tracking the
positions and heights of the outer maxima would show where they pass
through this threshold relative to the two folds.

Does the branch continue through infinitely many folds to patches of
arbitrarily large diameter? A second continuation problem concerns onset,
where the far-field spectral gap closes as $\mu\downarrow0$. The
stability of the patches along the curve under general perturbations is
also open.

\section*{Data availability}
The Zenodo archive contains the chart, fold and spatial certificates,
the input data and code for reproducing them, instructions for running
the checks, and SHA-256 hashes for all files~\cite{FiniteGrowthData}.

\section*{Use of AI tools}
The authors used Claude (Opus~5.5, Anthropic) to help edit the manuscript
and generate code, and Codex (OpenAI) for proofreading.

%======================================================================
\clearpage
\appendix
\section{Charts between the folds}\label{app:incoming}
The table lists the $29$ charts from the first fold to endpoint~$24$,
labeled by segment and, where a segment is subdivided, by the part
covered. The radius $R$ is exact, the decimal bounds are rounded upward
from the rational bounds, and $T(R)$ is the self-map bound in
\eqref{fg:radius}. Every row satisfies $q<1$ and $T(R)<R$.
{\small
\input{tables/incoming-chart-summary.tex}
}

\bibliographystyle{amsplain}
\bibliography{references}
\end{document}

%% file: framework.tex
\subsection{The scalar coordinate and the bordered equation}
\label{fg:framework}

For a variable quadratic coefficient $b$ write
\[
 F_b(u,\mu)=-((1+\Delta)^2+\mu)u+b u^2-u^3.
\]
All fields are real-valued functions on $\mathbb R^2$. Let $D_6$ act
by rotations through $\pi/3$ and reflection in the horizontal axis, and
let $D_2\subset D_6$ be generated by the two coordinate reflections.
A superscript $G$ denotes the closed subspace fixed by $G$.
For $a>0$ put
\[
 D_a=(1+\Delta)^2+a,\qquad X_a=H^4(\mathbb R^2),\qquad
 \|u\|_a=\|D_a u\|_{L^2},\qquad Y=L^2(\mathbb R^2).
\]
Equip $\mathcal X_a=X_a\times\mathbb R$ and
$\mathcal Y=Y\times\mathbb R$ with their Hilbert product norms. The group
fixes the scalar coordinate.
Fix a real bounded functional $\ell\in X_a^*$ and an offset $\ell_0$.
To use $\ell(u)-\ell_0$ as the branch coordinate $\tau$, we adjoin a
scalar equation to the stationary PDE. This gives the bordered system
\begin{equation}\label{fg:border}
 H_{b,\tau}(u,\mu)=(F_b(u,\mu),\ell(u)-\ell_0-\tau)=0.
\end{equation}
In the application $\ell(u)=\langle t,u\rangle_{L^2}$ for a fixed
compactly supported real $t$. We use the same $t$ and $\ell_0$ on every
chart even when $\ell$ is not $D_6$-invariant.
A solution graph is \emph{regular} if the derivative of
$H_{b,\tau}$ with respect to $(u,\mu)$ is an isomorphism in the
specified fixed space at every $\tau$.

\begin{lemma}[Whole-plane spaces and Fredholm index]\label{fg:fredholm}
The operator $D_a:X_a\to Y$ is an isomorphism, and
\begin{equation}\label{fg:embedding}
 \|u\|_{L^2}\le a^{-1}\|u\|_a,\qquad
 \|u\|_\infty\le\kappa_a\|u\|_a,\qquad
 \kappa_a=(8a^{3/2})^{-1/2}.
\end{equation}
Elements of $X_a$ are continuous and tend to zero at infinity. At every
$(u,\mu)\in\mathcal X_a^G$ with $\mu>0$, the derivative
$J= D_{(u,\mu)}H_{b,\tau}:\mathcal X_a^G\to\mathcal Y^G$ is Fredholm
of index zero, for $G=D_2$ or $D_6$. At every such zero the field is smooth.
\end{lemma}
\begin{proof}
The positive Fourier symbol of $D_a$ is $(1-|\xi|^2)^2+a$, equivalent
to $(1+|\xi|^2)^2$, and the first inequality holds because the symbol is
at least $a$.
For the unitary Fourier transform in two dimensions, Cauchy--Schwarz gives
the second inequality because
\[
 (2\pi)^{-2}\int_{\mathbb R^2}
 \frac{d\xi}{((1-|\xi|^2)^2+a)^2}
 =\frac1{4\pi}\int_{-1}^{\infty}\frac{dt}{(t^2+a)^2}
 \le\frac1{8a^{3/2}}.
\]
The same estimate shows that $\widehat u\in L^1$, so Fourier inversion
and the Riemann--Lebesgue lemma give continuity and decay.
Multiplication by $2bu-3u^2$ is compact from $H^4$ to $L^2$. On
each ball this follows from Rellich's theorem, and the multiplier tends
uniformly to zero outside expanding balls. The map
$(h,\eta)\mapsto(-D_\mu h,\eta)$ is an isomorphism on the indicated
fixed spaces. Its difference from
$J(h,\eta)=(-D_\mu h+(2bu-3u^2)h-\eta u,\ell(h))$ is the sum of a
compact multiplication operator and finite-rank terms. Thus $J$ has
index zero. Finally, $H^s(\mathbb R^2)$ is an algebra for $s>1$, and
$D_\mu^{-1}$ gains four derivatives. Iteration of
$D_\mu u=bu^2-u^3$ proves smoothness.
\end{proof}

\begin{lemma}[Green kernel and weighted localization]\label{fg:green}
For $\mu>0$, choose $\alpha_0>0$ with
$c_0=\mu-8\alpha_0^2-32\alpha_0^4>0$. The kernel of $D_\mu^{-1}$ satisfies
\[
 |G_\mu(x)|\le C_0 e^{-\alpha_0|x|_1},\qquad |x|_1=|x_1|+|x_2|,
\]
\[
 C_0=\frac{\pi/2+\arctan((1+6\alpha_0^2)/\sqrt{c_0})}
 {4\pi\sqrt{c_0}}.
\]
Every stationary $H^4$ solution with $\mu>0$ satisfies
$e^{\alpha|x|_1}u\in L^2$ for each $0<\alpha<\alpha_0$.
The same holds for each $v\in H^4$ with $D_uF_b(u,\mu)v=0$.
\end{lemma}
\begin{proof}
Write
$G_\mu(x)=(2\pi)^{-2}\int e^{i\xi\cdot x}
[(1-|\xi|^2)^2+\mu]^{-1}\,d\xi$.
For an intermediate contour shift $\xi+i\eta$, put
$t=1-|\xi|^2$ and $\beta=|\eta|^2\le2\alpha_0^2$. Then
\[
 \mathop{\rm Re}\bigl[(1-\textstyle\sum_j(\xi_j+i\eta_j)^2)^2+\mu\bigr]
 =(t+\beta)^2-4(\xi\cdot\eta)^2+\mu
 \ge(t+3\beta)^2+\mu-4\beta-8\beta^2>0.
\]
Choose $\epsilon_j\in\{-1,1\}$ with $\epsilon_j x_j=|x_j|$ (either
choice works at zero). Shifting coordinate $j$ by $i\alpha_0\epsilon_j$
gives $\beta=2\alpha_0^2$ on the final contour.
There are no poles in the intermediate strip, and the inverse symbol is
$O(|\xi|^{-4})$ uniformly there. Truncation to rectangles and vanishing
edge integrals therefore justify both contour shifts. At the final shift,
the integral of the absolute reciprocal symbol is at most
\[
 \pi\int_{-\infty}^{1}\frac{dt}{(t+6\alpha_0^2)^2+c_0}
 =\frac{\pi}{\sqrt{c_0}}
 \left[\frac\pi2+\arctan\frac{1+6\alpha_0^2}{\sqrt{c_0}}\right].
\]
This proves the kernel bound. For $0<\alpha<\alpha_0$, weighted Young's
inequality bounds $R=D_\mu^{-1}$ on weighted $L^2$ by
$M_\alpha=4C_0/(\alpha_0-\alpha)^2$.
Set $q=bu-u^2$, which tends uniformly to zero. Split it into its parts
inside and outside a sufficiently large ball so that
$\|q_{\rm out}\|_\infty\max(M_\alpha,1/\mu)<1$.
The equation $z=R(q_{\rm in}u)+R(q_{\rm out}z)$ has a unique weighted
$L^2$ solution by a Neumann series. Its forcing belongs to that space
because $q_{\rm in}u$ has bounded support. Weighted $L^2$ embeds in
unweighted $L^2$, where the same equation has a unique solution since
$\|R\|\le1/\mu$. That solution is the original $u$. For a kernel vector $v$, apply the same argument to
$v=R((2bu-3u^2)v)$.
\end{proof}

\begin{lemma}[Whole-plane transfer and the scalar source]
\label{fg:transfer}
Fix $a>0$ and $\Omega=(-d,d)^2$. Let $R_a=D_a^{-1}$ on the plane,
and let $T_a$ restrict a source to $\Omega$, apply the periodic inverse
there, and extend its output by zero. Then $T_a$ is self-adjoint on
$L^2(\mathbb R^2)$ and $\|T_a\|\le1/a$. If $M_f$ denotes multiplication by a real bounded $f$ vanishing
outside $\overline\Omega$, then
\begin{align*}
 \|(R_a-T_a)M_f\|^2
 &\le \int_\Omega |f(y)|^2\left\{
 \int_{\Omega^c}|G_a(x-y)|^2\,dx\right.\\[-2mm]
 &\hspace{30mm}\left.+\int_\Omega
 \left|\sum_{n\in\mathbb Z^2\setminus\{0\}}
 G_a(x-y+2dn)\right|^2\,dx\right\}\,dy.
\end{align*}
The same bound holds for $M_f(R_a-T_a)$ by adjoint duality.
For $g\in H^4(\mathbb R^2)$ supported in
$\overline\Omega$ and $t\in L^2$ supported there, put $e=D_a g-t$.
Then
\[
 (R_a-T_a)t=-(R_a-T_a)e,\qquad
 \|(R_a-T_a)t\|_{L^2}\le 2\|e\|_{L^2}/a.
\]
Consequently this last quantity also bounds the difference between
the scalar rows $\langle t,R_a\,\cdot\,\rangle$ and
$\langle t,T_a\,\cdot\,\rangle$.
\end{lemma}
\begin{proof}
The periodic Fourier multipliers are real and at most $1/a$, giving
self-adjointness and the norm bound after restriction and extension.
The periodic Green kernel is
\[
 \sum_{n\in\mathbb Z^2}G_a(x-y+2dn).
\]
This sum converges absolutely by Lemma~\ref{fg:green}.
For $x$ outside $\Omega$, the difference kernel is $G_a(x-y)$.
Inside $\Omega$, it is the negative of the sum over $n\ne0$. Integrating
its square over the two regions gives the Hilbert--Schmidt bound.
Exponential decay bounds the image sums by geometric series and makes
the spatial integrals finite. For the scalar identity,
the support and $H^4$ regularity of $g$ make its restriction an $H^4$
periodic function on the square. Both inverses therefore recover $g$
from $D_ag$.
Substituting $t=D_ag-e$ gives the identity, and the norm bounds for
$R_a$ and $T_a$ give the estimate. Self-adjointness gives the same
bound for the scalar functional.
\end{proof}

For a potential $V$ with Fourier truncation $V_N$, the truncation and
periodic approximation errors satisfy
\[
 \|M_VR_a-M_{V_N}T_a\|
 \le a^{-1}\|V-V_N\|_\infty
       +\|M_{V_N}(R_a-T_a)\|.
\]
If $t_v$ and $\rho_t$ bound the errors in the field and scalar rows,
the product norm bounds their combined error by $\sqrt{t_v^2+\rho_t^2}$. The noncompact parameter shift
adds $|\mu-a|/a$.

\subsection{Projection onto hexagonal symmetry}
The approximate solutions have the two coordinate symmetries. To obtain
an estimate in the hexagonal symmetry class, we first average the field
over $D_6$. Let $Pu(x)=|D_6|^{-1}\sum_{g\in D_6}u(g^{-1}x)$.
On product spaces it acts on the field and fixes the real coordinate.
Since $P$ commutes with $D_a$, it is an orthogonal projection also in the
graph norm. Write $J(x)=D_{(u,\mu)}H_{b,\tau}(x)$. Below,
$B:\mathcal Y^{D_2}\to\mathcal X_a^{D_2}$ is a bounded operator, which
need not commute with $P$.

\begin{lemma}[Residual and derivative at the projected center]\label{fg:cancellation}
Fix $b,\tau$ and a center $c\in\mathcal X_a^{D_2}$. Write
$v=Pc$, $w=(I-P)c$, $\|w\|\le s$. Suppose the following are bounds on
the full indicated spaces, including the scalar coordinate:
\[
 \|PBH_{b,\tau}(c)\|\le y_0,\quad
 \|P(I-BJ(c))\|_{\mathcal X_a^{D_2}\to\mathcal X_a^{D_6}}\le z_c,
 \quad \|PB\|\le M.
\]
Suppose $\|J(c+h)-J(c)\|\le d(\|h\|)$ on the segment $h=-\theta w$,
$0\le\theta\le1$, where $d$ is nonnegative on $[0,s]$ and satisfies
$d(\theta t)\le\theta d(t)$ for $0\le t\le s$, $0\le\theta\le1$. Then
\begin{equation}\label{fg:YZ}
 \begin{aligned}
 \|PBH_{b,\tau}(v)\|&\le Y:=y_0+z_c s+\tfrac12 M d(s)s,\\
 \|I-PBJ(v)\|_{\mathcal X_a^{D_6}\to\mathcal X_a^{D_6}}
 &\le Z:=z_c+M d(s).
 \end{aligned}
\end{equation}
An unprojected bound $\|BH(c)\|\le y_0$ is sufficient.
If $J_p$ is a surrogate with complete bounds
$\|P(I-BJ_p)\|\le e$ on all $D_2$ inputs and
$\|J(c)-J_p\|\le\delta_J$, one may take $z_c=e+M\delta_J$.
\end{lemma}
\begin{proof}
Taylor expansion and $Pw=0$ give
\[
 \begin{aligned}
 PBH(v)&=PBH(c)-PBJ(c)w+PB\mathcal R\\
       &=PBH(c)+P(I-BJ(c))w+PB\mathcal R,
 \end{aligned}
\]
where $\|\mathcal R\|\le\tfrac12 d(s)s$.
For the derivative estimate subtract $PB(J(v)-J(c))$ on invariant
inputs, where $P$ acts as the identity. The Taylor expansion uses the
entire bordered map. In particular its scalar row includes the change
in $\ell$ between the field components of $c$ and $Pc$.
\end{proof}

We next bound the change in $J$ when both the field and the parameter
vary. If $c=(u_c,\mu_c)$ and
$\|2b-6u_c\|_\infty\le L$, define
\begin{equation}\label{fg:variation}
 d_L(t)=\left[
 \left(\frac{t+L\kappa_a t+3\kappa_a^2t^2}{a}\right)^2
 +\left(\frac{t}{a}\right)^2\right]^{1/2}.
\end{equation}
Indeed, for $h=(p,\eta)$ of product norm at most $t$, the changed field
multiplier is $-\eta+(2b-6u_c)p-3p^2$ and the changed parameter column
is $-p$. Applying \eqref{fg:embedding} and Cauchy--Schwarz to these two
input columns gives \eqref{fg:variation}, and scaling the two column
bounds gives $d_L(\theta t)\le\theta d_L(t)$.
For the projected center $Pc$, replace $L$ by $L+6\kappa_a s$.

\begin{theorem}[Projected whole-plane chart]\label{fg:chart}
Let $I$ be a compact scalar interval, and let $c(\tau)$ be a continuous
family of centers. Suppose Lemma~\ref{fg:cancellation} applies uniformly
with the same bounded $B$ and constants $Y,Z,M,s$. Assume, uniformly on
the closed radius $R>0$ balls about $Pc(\tau)$ in $\mathcal X_a^{D_6}$,
that $\|J(Pc(\tau)+h)-J(Pc(\tau))\|\le d_v(\|h\|)$, with
$d_v(\theta t)\le\theta d_v(t)$ for $0\le t\le R$, $0\le\theta\le1$.
Suppose
\begin{equation}\label{fg:radius}
 q:=Z+M d_v(R)<1,\quad
 T(R):=Y+ZR+\tfrac12 M d_v(R)R<R,\quad
 \inf_{\tau\in I}\mu_c(\tau)-R>0.
\end{equation}
Then for every $\tau\in I$ there is a unique $D_6$-invariant zero
$x(\tau)$ of \eqref{fg:border} in its closed ball. These zeros form an
injective real analytic curve, with analytic continuation locally past
each endpoint. Every field is smooth and tends to zero at infinity.
\end{theorem}
\begin{proof}
On the invariant space use $T_\tau(x)=x-PBH_{b,\tau}(x)$. The map
$H_{b,\tau}$ sends the fixed space into $\mathcal Y^{D_6}$, and $PB$ maps
back to $\mathcal X_a^{D_6}$. The derivative bound and integrated Taylor remainder in
\eqref{fg:radius} make this a uniform contraction of each ball into
its strict interior. It has a unique fixed point. At any point in these
balls, $\|I-PBJ\|<1$, so $PBJ$ is invertible and $J$ is injective.
Lemma~\ref{fg:fredholm} makes $J$ surjective as well. Hence
$PB|_{\mathcal Y^{D_6}}=(PBJ)J^{-1}$ is invertible, and the fixed point
satisfies $H_{b,\tau}=0$.
At each fixed point the analytic implicit function theorem for $H$
gives a local solution graph extending to both sides of its scalar level.
The fixed point lies strictly inside its ball. Continuity of the graph and
of the centers keeps this local solution in the neighboring balls, where
uniqueness identifies it with their fixed points. The scalar equation gives
$\ell(u(\tau))=\ell_0+\tau$, so distinct levels give distinct solutions.
Differentiating yields $\ell(u'(\tau))=1$, so the curve is immersed. Spatial smoothness
and weighted localization follow from Lemmas~\ref{fg:fredholm} and \ref{fg:green}.
\end{proof}

\subsection{Joining charts and identifying folds}
For an ordinary $D_2$ chart take $P=I$ on the $D_2$ spaces and $s=0$.
The same proof applies, using the $D_2$ index in Lemma~\ref{fg:fredholm}.

\begin{lemma}[Ordinary charts and symmetry propagation]\label{fg:propagate}
Let $x(\tau)$ be a continuous solution graph of \eqref{fg:border} in
$\mathcal X_a^{D_2}$ on an interval, with $\mu(\tau)>0$ and invertible
$D_2$ bordered derivative throughout. If one root belongs to
$\mathcal X_a^{D_6}$, so does every root on the graph.
\end{lemma}
\begin{proof}
The invariant locus is closed. At an invariant root, the restriction of
the derivative to $\mathcal X_a^{D_6}\to\mathcal Y^{D_6}$ is injective
and has index zero by Lemma~\ref{fg:fredholm}, so is invertible. Its
implicit function theorem and uniqueness for the ordinary $D_2$ curve
make the invariant locus relatively open. Connectedness proves the
claim. The restriction is well defined because the scalar coordinate carries
the trivial action.
\end{proof}

\begin{lemma}[Comparing chart endpoints]\label{fg:gluing}
For positive reference parameters $a,c$,
\[
 \|(h,\eta)\|_{\mathcal X_a}\le
 \gamma(c,a)\|(h,\eta)\|_{\mathcal X_c},\qquad
 \gamma(c,a)=\max(1,a/c).
\]
Suppose two chart endpoints solve the same PDE and the same scalar
equation. If one endpoint root belongs to the other's
symmetry space and uniqueness ball, they are the same root. For two $D_6$ charts with identical
projected centers it suffices that either
$\gamma(c,a)R_c\le R_a$ or $\gamma(a,c)R_a\le R_c$.
For a $D_6$ root estimated about an unprojected center $z$, its distance
to $Pz$ is no larger. In the opposite direction a projected radius $R$
and symmetry error $s=\|(I-P)z\|$ give the distance bound
$\sqrt{R^2+s^2}$ to $z$, in a common reference.
\end{lemma}
\begin{proof}
The Fourier multiplier of $D_aD_c^{-1}$ is
$(q+a)/(q+c)$, $q=(1-|\xi|^2)^2\ge0$, bounded by $\gamma(c,a)$.
The scalar coordinate is unchanged. Orthogonality gives the last two
statements, including the scalar coordinate in the projected error.
At a common root, invertibility of its
bordered derivative also identifies the local analytic germs.
\end{proof}

\begin{lemma}[Agreement on a scalar overlap]\label{fg:overlap}
Let $x_i:I_i\to\mathcal X_a^{D_6}$, $i=1,2$, be continuous solution
graphs of the same bordered equation, with invertible bordered
derivatives at every root. If $I_1\cap I_2$ is a nonempty interval and
the graphs agree at one level in that interval, they agree throughout
the intersection. In particular, if the interval of a fold chart lies
within the interval of a joined graph, one common root identifies the
fold chart with the corresponding part of that graph.
\end{lemma}
\begin{proof}
In the intersection let $E=\{\tau:x_1(\tau)=x_2(\tau)\}$. Continuity
makes $E$ relatively closed. At a level in $E$, the implicit function
theorem gives a neighborhood of the common root containing a unique
solution graph. Continuity puts both graphs in that neighborhood for
all sufficiently close levels in the intersection, so $E$ is relatively
open, including at its endpoints. Since $E$ is nonempty and the
intersection is connected, $E=I_1\cap I_2$. Different reference values
$a$ define the same $H^4$ topology, so the norms may first be converted
by Lemma~\ref{fg:gluing}.
For consecutive charts, local uniqueness at the shared endpoint gives
a single analytic continuation through the join.
\end{proof}

\begin{lemma}[Augmented invertibility and a simple fold]\label{fg:augmented-fold}
Fix $G\in\{D_2,D_6\}$. Suppose $\mu_*>0$ and
$(u_*,v_*,\mu_*)\in X_a^G\times X_a^G\times\mathbb R$ solves
\[
 F_b(u_*,\mu_*)=0,\qquad L v_*=0,\qquad \|v_*\|_{L^2}^2=1,
 \quad L=D_uF_b(u_*,\mu_*).
\]
If the derivative of this augmented map into $Y^G\times Y^G\times
\mathbb R$ is invertible, then
\[
 \ker L=\operatorname{span}\{v_*\},\qquad
 \alpha=\langle v_*,-u_*\rangle\ne0,\qquad
 \beta=\langle v_*,(2b-6u_*)v_*^2\rangle\ne0.
\]
There is a local stationary curve with $u_\xi(0)=v_*$,
$\mu_\xi(0)=0$ and $\mu_{\xi\xi}(0)=-\beta/\alpha\ne0$.
\end{lemma}
\begin{proof}
The self-adjoint operator $L$ on $Y^G$, with domain $H^4_G$, has
closed range and index zero by the positive-mass compact-perturbation
argument in Lemma~\ref{fg:fredholm}. Thus its range is the orthogonal
complement of its kernel. The augmented derivative sends $(p,z,\eta)$ to
\[
 (Lp-\eta u_*,\ Lz+(2b-6u_*)v_*p-\eta v_*,\ 2\langle v_*,z\rangle).
\]
If $z\in\ker L$ is orthogonal to $v_*$, then $(0,z,0)$ is in its
kernel, so $z=0$. If $\alpha=0$, its first row is orthogonal to $v_*$
for every input, contradicting surjectivity. If $\beta=0$, the range
description gives $z$ with $Lz=-(2b-6u_*)v_*^2$. Adding a multiple of
$v_*$ makes $\langle v_*,z\rangle=0$. Then $(v_*,z,0)$ is a nonzero
augmented kernel vector, again a contradiction.
To construct the local curve, observe that the derivative of
$(F_b(u,\mu),\langle v_*,u-u_*\rangle-\xi)$ in $(u,\mu)$ is
invertible. Pairing its first row with $v_*$ determines $\eta$ because
$\alpha\ne0$. Inverting $L$ on the orthogonal complement gives the
complementary field, and the scalar row determines its kernel part.
The implicit function theorem supplies the curve. Differentiating once
gives $u_\xi(0)=v_*$ and $\mu_\xi(0)=0$. Differentiating twice and
pairing with $v_*$ gives $\alpha\mu_{\xi\xi}(0)+\beta=0$.
\end{proof}

\begin{lemma}[Folds on the joined curve]\label{fg:folds}
Suppose a separately enclosed fold $x_*$ has a simple field kernel
in the $D_6$ fixed space and belongs to a scalar chart on a fixed
interval containing its entire scalar-level enclosure. If a
root of this chart is identified with a chain root by
Lemma~\ref{fg:gluing}, its fold lies on the joined continuum. If a smooth
local fold coordinate $\xi$ satisfies $u_\xi(0)=v_*$,
$\mu_\xi(0)=0$, $\mu_{\xi\xi}(0)\ne0$, and $\ell(v_*)\ne0$, then
\[
 \frac{d^2r}{d\tau^2}(\tau_*)=
 -\frac{\mu_{\xi\xi}(0)}{\ell(v_*)^2}.
\]
\end{lemma}
\begin{proof}
The identified root connects the two chart images. The fold is a
root of the attached chart, whose interval covers its uncertain
level. The chain rule, $d\tau/d\xi=\ell(v_*)$, and the vanishing first
derivative give the formula.
\end{proof}

\subsection{Locating peaks and ruling out radial symmetry}
\label{fg:geometry}
Let $Q=[-12/5,12/5]^2$, let $\mathcal R_k$ denote rotation through
$k\pi/3$, and set
\[
 \begin{gathered}
 K_0=Q,\qquad K_k^{\rm in}=\mathcal R_k((0,7)+O),\\
 K_k^{\rm out}=\mathcal R_k((25/2,0)+Q),\quad 0\le k\le5,
 \end{gathered}
\]
where $O$ is the convex hull, in the listed cyclic order, of
\[
 \begin{gathered}
 (33/10,0),(23/10,23/10),(0,33/10),(-23/10,23/10),\\
 (-33/10,0),(-23/10,-23/10),(0,-33/10),(23/10,-23/10).
 \end{gathered}
\]
Each region has its geometric center as designated point. We refer to
$K_0$ as the central square, the six octagons $K_k^{\rm in}$ as the
inner regions, and the six squares $K_k^{\rm out}$ as the outer regions.

\begin{lemma}[Packing, components, and labels]\label{fg:components}
The thirteen closed regions above are pairwise disjoint. If a continuous
field is greater than $h$ at a region's center and less than $h$ on its
entire boundary, the global component of $\{u>h\}$ containing the center
is bounded and lies in that region's interior. This component contains a
local maximum of value greater than $h$. Thus simultaneous
inequalities give distinct components in the corresponding regions.
If two compact enclosing regions contain a point $p$ with $u(p)>h$ and
$u<h$ on both boundaries for the same field, both enclose the component
of $\{u>h\}$ containing $p$.
\end{lemma}
\begin{proof}
The square has circumradius $12\sqrt2/5<7/2$, and the octagon has
circumradius $33/10<7/2$, since $2(23/10)^2<(33/10)^2$.
Distinct inner centers are at least $7$ apart, and distinct outer centers
are at least $25/2$ apart. Inner--outer squared distances are at least
\[
 49+625/4-(175/2)\sqrt3>49.
\]
The last inequality follows by squaring
$625/4>(175/2)\sqrt3$, both sides positive. Distances from the central
square's center are $7$ and $25/2$. The circumradius estimates prove disjointness.
An open subset of $\mathbb R^2$ is locally path connected, so its connected
components are path connected. A path from the center's component to the
exterior would cross a boundary where $u<h$, which is impossible. The
closure of this component is therefore compact. By continuity its
boundary has value $h$, so the maximum on its closure is attained inside
the component and is a local maximum of $u$. Finally
the global superlevel component of a fixed point is unique, regardless
of the chosen enclosure.
\end{proof}

\begin{lemma}[Nonradiality]\label{fg:nonradial}
Under the inequalities of Lemma~\ref{fg:components} for the central
square and the six inner octagons, a
localized $D_6$ field is nonradial, provided $h>0$.
\end{lemma}
\begin{proof}
If radial about the origin, its value above $h$ at $(0,7)$ would make
the entire radius-$7$ circle a connected subset of $\{u>h\}$. That
circle contains all six inner centers, contradicting their membership
in different enclosed components. If radial about a center $c\ne0$,
the field is invariant under the half-turn about $c$ and, by $D_6$,
under the half-turn about the origin. Their composition is translation
by $2c$. Invariance under a nonzero translation and decay at infinity
force the field to vanish identically, again a contradiction.
\end{proof}

\begin{theorem}[Finite growth and common-parameter coexistence]
\label{fg:finite}
Fix $b$ and $h>0$. Suppose that finitely many regular $D_6$ solution
charts of \eqref{fg:border} with $\mu>0$, including any attached fold
charts, join at common solutions to form a compact connected curve.
Assume on every chart that the central square and six inner regions
satisfy the center and boundary inequalities of Lemma~\ref{fg:components}.
One may track a component through a change of enclosure by the
same-point criterion of that lemma, provided the enclosures used on each
chart are pairwise disjoint, also from any outer regions used there.
Suppose two subarcs $A,B$ satisfy the following conditions:
\begin{enumerate}
\item On $A$ every outer region is entirely below $h$.
\item On $B$ every outer center is above $h$ and every outer boundary is
below $h$.
\item The endpoint parameter enclosures of each subarc force its
continuous $\mu$ image to contain the same nondegenerate interval
$I_\mu=[\mu_-,\mu_+]$.
\end{enumerate}
Then for every $r\in[-\mu_+,-\mu_-]$ the curve contains two distinct
smooth localized nonradial stationary states, one outer-absent and one
outer-present. The latter has at least thirteen separated superlevel
components in the designated regions, and the original seven labels
persist throughout. Any identified nondegenerate folds belong to this
same continuum, with curvature signs given by Lemma~\ref{fg:folds}.
\end{theorem}
\begin{proof}
The chart and gluing results give the connected curve of PDE
solutions. Lemmas~\ref{fg:components} and \ref{fg:nonradial} give its
spatial conclusions. If endpoint values lie in $[a_0,a_1]$ and
$[b_0,b_1]$ with $a_1\le b_0$, the intermediate value theorem gives
every value of $[a_1,b_0]$. The same argument applies with the endpoints
interchanged.
Applying this fact to each subarc supplies two states at each common
$\mu$. Their incompatible outer occupancy proves that they differ.
Negating $\mu$ gives the stated $r$ interval.
\end{proof}

\begin{corollary}[Qualitative persistence in the quadratic coefficient]
\label{fg:b-persistence}
Suppose the hypotheses of Theorem~\ref{fg:finite} hold at $b=b_0$ on
a compact regular scalar graph, and the endpoint enclosures on each subarc bracket the common interval
with a strictly positive margin on both sides. Suppose all spatial
inequalities have strict uniform margins, and the identified folds are
nondegenerate interior points of their attached regular charts. Then
there exists $\varepsilon>0$ such that the same finite growth and
coexistence conclusion, with the same fixed common interval and fixed
regions, holds for every $|b-b_0|<\varepsilon$. Each specified fold
persists with its curvature sign.
\end{corollary}
\begin{proof}
The polynomial map $H_{b,\tau}$ is jointly analytic in $(u,\mu,b,\tau)$.
Invertibility along the compact scalar graph and the parameter implicit
function theorem give finitely many local continuations. On overlapping
neighborhoods they agree by local uniqueness. After shrinking the
$b$ interval, we obtain a graph over the original compact scalar interval.
The endpoint charts extend locally by the same implicit function theorem.
The uniform embedding and compactness preserve the strict spatial
inequalities and positivity of $\mu$.
The finite strict endpoint margins preserve coverage of the same fixed
common parameter interval. At each fold, $\partial_\tau\mu=0$ and
$\partial_\tau^2\mu\ne0$. The scalar implicit function theorem applied
to $\partial_\tau\mu(b,\tau)$ continues the critical point in $b$.
Continuity preserves the sign of $\partial_\tau^2\mu$ there.
At the continued critical point $u_\tau$ lies in the field kernel and
$\ell(u_\tau)=1$. Injectivity of the bordered derivative makes the field
kernel one-dimensional. Since $D_uF_b$ has index zero, its range has
codimension one. Surjectivity of the bordered derivative then gives
$\partial_\mu F_b\notin\operatorname{ran}D_uF_b$. Thus the continued critical
point is a simple fold in the fixed space.
Theorem~\ref{fg:finite} gives the spatial and coexistence conclusions.
\end{proof}

%% file: body.tex
\section{Error bounds for the approximate solutions}\label{sec:estimates}
\subsection{Compact centers and graph coordinates}
Use the isometry $(u,\mu)\mapsto(D_a u,\mu)$ from $\mathcal X_a$ to
$\mathcal Y$ of Section~\ref{sec:framework}. In these coordinates the
field increment is $w=D_a\,\delta u$ and $\delta u=R_aw$. We use the
same letters $B$ and $J$ for the operators in these coordinates.
Throughout the continuation the scalar equation is
$\ell(u)-\ell_0=\tau$, where $\ell(u)=\langle t,u\rangle_{L^2}$,
$t\in H^4_{D_2}(\R^2)$ is compactly supported, $\|t\|_{L^2}\le1$, and
both $t$ and the offset $\ell_0$ are fixed.

On the square $\Omega_d=(-d,d)^2$, with $d=70$, we approximate the field
by cosine polynomials with rational coefficients and indices at most
$190$. We extend each polynomial by zero outside the square. On each
face, identities among the coefficients give
zero traces for the value and second normal derivative. The first and
third normal derivatives vanish term by term in the cosine expansion.
These identities hold for each coefficient of the polynomial in the
continuation parameter, so every field center extends by zero to an
$H^4$ function.

With $\sigma$ a local affine coordinate in $\tau$, the center is a cubic
\[
 c(\sigma)=(u_c(\sigma),\mu_c(\sigma)),\qquad
 u_c(\sigma)=\sum_{j=0}^3 U_j\sigma^j,\qquad
 \mu_c(\sigma)=\sum_{j=0}^3 m_j\sigma^j.
\]
Its scalar equation is the identity
$\ell(u_c(\sigma))-\ell_0=\tau_0+\sigma(\tau_1-\tau_0)$, where
$\tau_0,\tau_1$ are the levels at $\sigma=0,1$. The residual has degree
at most nine in $\sigma$, and the potential $V=2b u_c-3u_c^2$ has degree
at most six. At each point of a chart interval, the value of a
polynomial is a convex combination of its Bernstein coefficients.
Bounds on ten residual coefficients and seven derivative coefficients
therefore cover the entire interval. De Casteljau subdivision
gives the coefficients on each smaller interval by exact convex combinations.

\subsection{Preconditioning and the Fourier tail}
At a center the derivative in graph coordinates is
\[
 J(c)(w,\eta)=
 \bigl(-w+(a-\mu_c)R_aw+VR_aw-\eta u_c,\ \langle t,R_aw\rangle\bigr).
\]
The periodic comparison operator $J_p$ retains $-w$ on the whole plane, omits
the mass shift $(a-\mu_c)R_a$, and replaces $VR_a$ and the scalar row
by $V_m T_a$ and $\langle t,T_a\,\cdot\,\rangle$, respectively.
Here $V_m$ is the potential truncated at index $m$ on $\Omega_d$ and
extended by zero, and $T_a$ is the periodic inverse of Lemma~\ref{fg:transfer}
with restriction and zero extension. The parameter column $-u_c$ is unchanged.

Let $Q_N$ project orthogonally onto the scalar coordinate and the cosine
modes on $\Omega_d$ with $\max(i,j)\le N$, normalized in $L^2$
and extended by zero. The preconditioner acts by a matrix $B_N$ on this
space and by $-I$ on its orthogonal complement, including exterior
fields. The matrix cutoff is usually $N=70$. Let $N_0$ bound the indices
of the field center and the scalar source $t$. For $K\ge\max(N+m,N_0)$,
suppose $d_K\ge\norm{(I-BJ_p)Q_K}$.
The bound $d_K$ includes the output modes above $N$. For inputs above
$K$, multiplication by $V_m$ produces modes above $N$, and the finite
support of $t$ makes the scalar row vanish. For inputs supported outside
$\Omega_d$ the defect vanishes. Thus the potential term on interior
modes above $K$ gives
\[
 \norm{I-BJ_p}\le
 \left(d_K^2+\frac{\|\widehat V_m\|_{\ell^1}^2}
 {D_{\rm tail}^2}\right)^{1/2},\qquad
 D_{\rm tail}:=
 \left[\left(\frac\pi d\right)^2(K+1)^2-1\right]^2+a,
\]
where the numerator uses the full periodic Fourier series and
$(\pi/d)^2(K+1)^2\ge1$. Here $D_{\rm tail}$ is a lower bound
for every omitted diagonal symbol. The square root comes from splitting the input at
$K$ and applying Cauchy--Schwarz. Separate bounds cover the retained
block, the action of high input modes on low outputs, all omitted
outputs, and the tail of the parameter column. The omitted outputs are
bounded by exact Parseval totals minus lower enclosures of the retained
outputs.

For a compact residual $h$ at the unprojected center, orthogonality gives
\[
 \norm{Bh}^2=\norm{B_NQ_Nh}^2+\norm{(I-Q_N)h}^2.
\]
All nonzero compact residual modes through index $3N_0$ are included,
with exact nonlinear convolution and enclosed elliptic multipliers.
The same $B_N$ acts on every residual coefficient. Lemma~\ref{fg:cancellation}
then gives a residual bound at $Pc$. The projected field is supported
in the union of the rotated and reflected copies of $\overline\Omega_d$.

Lemma~\ref{fg:transfer} bounds the difference between the periodic and
whole-plane potential and scalar rows. The additional mass term has
operator norm at most $|a-\mu_c|/a$.

\subsection{Projected norm estimates}
Let $g\in\mathcal Y^{D_2}$ satisfy $\|Pg\|\le p$. For a bounded row
functional $v$, write $B=U+gv+E$, where $U=\operatorname{diag}(-I,1)$.
Since $\|PU\|\le1$,
\begin{equation}\label{eq:rankB}
 \|PB\|\le 1+p\|v\|+\|E\|.
\end{equation}
For the complete periodic defect $E_p=I-BJ_p$, subtracting a retained
rank-one operator before projection gives
\begin{equation}\label{eq:rankE}
 \norm{P E_p}\le p\norm v+\norm{E_p-gv}.
\end{equation}
We bound the remainder before applying $P$, where the retained and
omitted modes are orthogonal.

For a residual coefficient with preconditioned output $y$, suppose
$\|Q_N y-y_L\|\le\epsilon_L$ and $\|(I-Q_N)y\|\le t_H$, with
$g,y_L\in\operatorname{ran}Q_N$. Subtracting $\lambda g$ and using
orthogonality before projection gives, for any $\lambda\in\mathbb R$,
\[
 \|Py\|\le p|\lambda|+
 \sqrt{\|y_L-\lambda g\|^2+t_H^2}+\epsilon_L .
\]

\subsection{Nonlinear variation and spatial range bounds}
The coefficient $L$ in \eqref{fg:variation} bounds
$\|2b-6u_c\|_\infty$. We enclose the range of the field using second
derivatives. For a compactly supported $C^2$ function $f$ sampled on a square mesh of spacing $h_g$,
assume $|f_{xx}|\le M_{xx}$, $|f_{xy}|\le M_{xy}$ and
$|f_{yy}|\le M_{yy}$. At a nonzero global extremum $x_*$,
$\nabla f(x_*)=0$. A nearest mesh point differs by at most $h_g/2$ in
both coordinates. Taylor's theorem yields
\begin{equation}\label{eq:hessian-grid}
 |f(x_*)-f(x_{\rm mesh})|
 \le\frac{h_g^2}{8}(M_{xx}+2M_{xy}+M_{yy}).
\end{equation}
The constant exterior value is included separately.
Write $A_{ij}/D$ for the full Fourier coefficient at a nonnegative
index $(i,j)$. Reflection symmetry gives the same coefficient at each
sign choice. Differentiating the Fourier series termwise bounds
each second derivative by the sum of the absolute values of its Fourier
coefficients. With these choices, $M_{xx}+2M_{xy}+M_{yy}$ equals
\[
 \left(\frac\pi d\right)^2
 \sum_{i,j}(1+\mathbf1_{i>0})(1+\mathbf1_{j>0})
       \frac{|A_{ij}|}{D}(i+j)^2.
\]
Applying this estimate to the Bernstein coefficient fields, including
the uniform difference to the chart center when the cubic changes, gives
bounds for $\|2b-6u_c\|_\infty$ below $5.684$ and $5.655$ on the centers
for segments $24$ and $25$, respectively. We use $L=5.8$.

\section{The folds and their continuation}\label{sec:application}
\subsection{The two folds}
At a fold the linearized field equation has a nonzero kernel vector
$v$. We enclose the solution and this vector together by solving
\[
 F(u,\mu)=0,\qquad D_uF(u,\mu)v=0,\qquad \norm v_{L^2}^2=1
\]
in the symmetry space of the fold. We bound the residual and derivative
on the whole plane. In the local coordinate $\xi$ of
Lemma~\ref{fg:augmented-fold}, $u'(0)=v$. Self-adjointness gives
\[
 \alpha=\ip{v}{F_\mu}=-\ip{v}{u},
 \qquad \beta=\ip{v}{D_u^2F[v,v]}
             =\int_{\R^2}(2b-6u)v^3,
 \qquad \mu''(0)=-\frac\beta\alpha.
\]
By Lemma~\ref{fg:augmented-fold}, invertibility of the augmented
derivative gives a simple field kernel and the two nonzero coefficients
$\alpha$ and $\beta$. We normalize $v$ in $L^2$ and measure the
enclosure error in the product of the two graph norms and the scalar
norm.
At the first fold, the graph-product radius $10^{-7}$ and the
coefficient enclosures give
\[
 \begin{split}
 \alpha&\in[-6.171249037050,-6.171244285860],\\
 \beta&\in[-0.125095224247,-0.125086513029],\\
 \mu''(0)&\in[-0.020270664789,-0.020269237601].
 \end{split}
\]
The field and the normalized kernel vector at this fold belong to the
$\Dsix$ fixed space, and the kernel is simple also in the $D_2$ fixed
space. The fold is a local minimum of $r=-\mu$ near $-0.32509457625$.
At the second fold, near $\mu=0.24180119178$,
\[
 \alpha\in[-2.530969430478,-2.529986054592],\qquad
 \beta\in[0.137699202210,0.139400176272],
\]
so $\mu''>0$ and $r$ has a strict local maximum. Here the augmented
system gives a simple kernel in the $\Dsix$ fixed space.
The parameter values at the first and second folds satisfy
\[
 |\mu_*-0.32509457624789584|<10^{-7},\qquad
 |\mu_{**}-0.24180119178365772|<10^{-5},
\]
respectively.

The chart identifications below give an injective bordered derivative
at each fold. Since $D_uF\,v=0$, this forces $\ell(v)\ne0$. Changing from $\xi$ to
$\tau$ multiplies the $r$ curvature by $1/\ell(v)^2$
(Lemma~\ref{fg:folds}).

\subsection{Continuation from the first fold to the second}
Number the successive segment endpoints $0,1,\ldots$ in increasing
order of the scalar level $\tau$. Segment $j$ runs from endpoint $j$ to
endpoint $j+1$, with the first chart extended slightly to the left of
endpoint $0$. Segments $20$--$22$ are subdivided, so that $29$ charts
cover the range up to endpoint $24$. Appendix~\ref{app:incoming} gives their radii
and contraction bounds. The least margin in the self-map inequality
exceeds $2.1574\cdot10^{-8}$ and occurs on segment $19$.

At $\sigma=0$ the first chart has the same center as the first fold
enclosure. The fold coordinate satisfies $|\sigma_*|\le3\cdot10^{-6}$
and hence lies in the chart interval $[-10^{-5},1]$.
Bounding the three nonconstant terms of the cubic with the unrounded
scalar error and adding the fold error gives a graph distance below $6\cdot10^{-7}$
from the center at $\sigma_*$. This lies within the chart radius
$2\cdot10^{-5}$. Hence the fold is the chart solution at its own scalar
level. Lemma~\ref{fg:propagate} propagates its $D_6$ symmetry through
the ordinary $D_2$ charts as their shared roots are identified.

Segment $22$ is covered by four charts, one on each quarter. The two
middle charts have radius $4\cdot10^{-5}$ and satisfy
\[
 \begin{array}{c|cc}
 &q&\hbox{self-map upper bound}\\ \hline
 \hbox{middle left}&<0.897912179&<3.895399\cdot10^{-5}\\
 \hbox{middle right}&<0.812115490&<3.889225\cdot10^{-5}.
 \end{array}
\]
At each of the $28$ joins, the unprojected endpoint centers agree in
field, parameter and scalar level. After the norm conversion in
Lemma~\ref{fg:gluing}, one endpoint root lies in the other chart's
uniqueness ball. Across the change from $D_2$ to $D_6$ we use the
already invariant root in the projected ball.

The projected chart on segment $23$ has radius $10^{-4}$,
contraction below $0.929987207$, and self-map bound below
$9.705612\cdot10^{-5}$. For the second fold we use a separate chart centered at the exact fold
$(u_{**},\mu_{**})$. Let $\tau_{**}=\ell(u_{**})-\ell_0$ and let
$v_{**}$ be its normalized kernel vector. At a prescribed level $\tau$
the residual at the fold is $(0,\tau_{**}-\tau)$. Since
$D_uF\,v_{**}=0$, the inverse bordered derivative at the fold sends
$(0,1)$ to $(v_{**}/\ell(v_{**}),0)$. The enclosure of the nonzero
pairing $\ell(v_{**})$ thus bounds the correction due to the scalar
residual. The contraction and self-map inequalities hold in the ball
of radius $4\cdot10^{-5}$ about the fold on a fixed interval containing
the entire enclosure of $\tau_{**}$. At $\tau_{**}$ the fold itself is
the unique root in this ball.

The midpoint of the fixed interval has the scalar level of endpoint~$24$. The root at that level lies within $4.690585\cdot10^{-5}$ of the
projected center there, inside the uniqueness ball of radius $10^{-4}$
for segment~$23$. The roots therefore coincide, joining the second
fold to the curve through the first.

\subsection{Continuation to the outer-present subarc}
Eight further local charts extend the same continuum beyond endpoint $24$.
On each half-segment let $\sigma$ increase from $0$ to $1$. The last
quarter of segment $24$ requires two charts, each with its own
preconditioner. The last row ends three quarters of the way through
segment $25$. The upper bounds are rounded outward.
\begin{center}\small
\begin{tabular}{cccrrr}\toprule
Segment & Half & $\sigma$ interval & $R$ & $q$ upper & $T(R)$ upper\\\midrule
$24$ & $0$ & $[0,1/2]$ &$4\cdot10^{-5}$&$.927603194$&$3.950333\cdot10^{-5}$\\
$24$ & $0$ & $[1/2,1]$ &$5\cdot10^{-5}$&$.955135798$&$4.979324\cdot10^{-5}$\\
$24$ & $1$ & $[0,1/2]$ &$10^{-4}$&$.946239519$&$9.933826\cdot10^{-5}$\\
$24$ & $1$ & $[1/2,3/4]$ &$10^{-4}$&$.825255494$&$9.065862\cdot10^{-5}$\\
$24$ & $1$ & $[3/4,1]$ &$10^{-4}$&$.825170774$&$9.242329\cdot10^{-5}$\\
$25$ & $0$ & $[0,1/2]$ &$8\cdot10^{-5}$&$.822172993$&$7.684062\cdot10^{-5}$\\
$25$ & $0$ & $[1/2,1]$ &$5\cdot10^{-5}$&$.802288287$&$4.628596\cdot10^{-5}$\\
$25$ & $1$ & $[0,1/2]$ &$10^{-4}$&$.831351862$&$8.677065\cdot10^{-5}$\\\bottomrule
\end{tabular}
\end{center}
At all eight joins the endpoint centers agree exactly and one endpoint
root lies in the other chart's uniqueness ball. The final scalar level is approximately
$2.6674154552188454$. The final center parameter is approximately
$0.2469671436924761$, and the parameter of the solution differs from it
by at most $10^{-4}$.

For example, on the last chart let $M$ bound $\|PB\|$, $e$ bound the periodic
projected defect, and write $y_0,s,Y,Z$ as in Lemma~\ref{fg:cancellation}.
The bounds are
\[
 \begin{aligned}
 M&<20.866637178,&e&<0.449822561623,\\
 y_0&<3.827045545082\cdot10^{-6},&s&<3.607468274328\cdot10^{-6},\\
 Y&<6.607800664965\cdot10^{-6},&Z&<0.771905081455.
 \end{aligned}
\]
Here $a>0.24650$, $\kappa_a<1.026$, $L=5.8$, and $R=10^{-4}$.
Adding the whole-plane transfer errors for the field and scalar rows
and the contribution of the mass shift to the preconditioned defect
gives $z_c<0.769761$. Substituting this bound and the symmetry error $s$
in \eqref{fg:YZ} gives the displayed bounds on $Y$ and $Z$.
The nonlinear derivative increment satisfies
$M d_{L+6\kappa_a s}(R)<0.059447$.
Thus
\[
 q<0.831352<1,\qquad
 T(R)<8.677065\cdot10^{-5}<R,
 \qquad \inf\mu_c-R>0.245964.
\]
The self-map margin exceeds $1.3229\cdot10^{-5}$. The chart for the
second fold straddles endpoint $24$. Its entire interval now lies within
segments $23$ and $24$. The fold chart and the continuation curve share
the root at endpoint $24$, so Lemma~\ref{fg:overlap} identifies them
throughout the fold chart.
Thus the second fold lies on the curve formed by the $37$ charts.

\section{Spatial configuration and parameter overlap}\label{sec:spatial}
We now locate the peaks along the curve. The difference between the two
configurations is easiest to see in the profile through an outer square
(Figure~\ref{fig:configurations}). Figure~\ref{fig:surface} shows the
relative heights of the inner and outer peaks.
\input{figs-spatial}
\subsection{Uniform bounds for the central and inner regions}
We use the central square, six inner octagons and six outer squares of
Section~\ref{fg:geometry}. On each chart we enclose the inner components in octagons.
The separate estimates at the first fold use squares with the same
centers. At that fold each pair of enclosures contains the same
above-threshold point, with the field below threshold on both boundaries.
Lemma~\ref{fg:components} therefore identifies the enclosed component.

Bounds on the first derivatives extend the boundary estimates from
mesh points to the segments between them. Bounds on the Bernstein
coefficients cover the entire chart interval. To prove absence we bound
the field throughout the outer square. In each estimate we include the
pointwise error between the approximate field and the solution.
For a projected root with graph radius $R$
and symmetry-distance bound $s$, Lemma~\ref{fg:gluing} and
\eqref{fg:embedding} give
\[
 \norm{u-u_c}_\infty\le\kappa_a\sqrt{R^2+s^2}.
\]
For the central square and the inner octagons, the following bounds
hold on all $37$ charts.
\[
 \begin{array}{c|cc}
 & u(\text{center}) & \max_{\partial K} u \\ \hline
 K=K_0 & >1.2225 & <0.2010\\
 K=K_k^{\rm in} & >0.9825 & <0.0935 .
 \end{array}
\]
For the eight terminal pieces the spatial bounds include the uniform
difference between the cubic used for the spatial evaluations and the
cubic used for continuation.

\subsection{Six outer peaks on the final subarc}
Write $\sigma$ for the local parameter on segment $25$, half $1$.
The last chart covers $\sigma\in[0,1/2]$.
On the subinterval
\begin{equation}\label{eq:present-subarc}
 \sigma\in[3/8,1/2],
\end{equation}
the four Bernstein coefficients of the center field evaluated at $(25/2,0)$
have respective lower bounds
\[
 .400582990959,\quad .401245979826,\quad
 .401909961828,\quad .402574929923.
\]
Here $R\le10^{-4}$, $s\le10^{-5}$ and $a\ge .24$. Evaluating
$\kappa_a$ at $a=.24$ gives the upper bound $1.04$. The pointwise error
relative to the unprojected center therefore satisfies
\[
 \|u-u_c\|_\infty\le 1.04\sqrt{(10^{-4})^2+(10^{-5})^2}<.000104518707.
\]
Including this error gives the following bounds for the solution on
the entire subarc \eqref{eq:present-subarc}.
\begin{center}
\begin{tabular}{lrr}\toprule
Region&Lower bound at center&Upper bound on boundary\\\midrule
Central&$1.4672107853$&$.1980112407$\\
Inner representative&$1.3597857602$&$.0904078836$\\
Outer representative&$.4004784722$&$.0876773585$\\\bottomrule
\end{tabular}
\end{center}
In each region the value at the center exceeds $h=2/5$ and the boundary
values lie below $h$.
Lemma~\ref{fg:components} gives a bounded component
and an interior maximum in each region, and $\Dsix$ symmetry carries
the outer estimate to all six outer squares.

\subsection{Coexistence at every parameter in an explicit interval}
On segment $21$ both charts have radius $6\cdot10^{-5}$. Throughout
this segment, $u<.3402111824<h$ everywhere in the representative outer
square. By symmetry all six outer squares lie below threshold.
The range of $\mu$ on this subarc contains
\begin{equation}\label{eq:absent-image}
 I_{\rm absent}=[.24399457054747728,.24750374491743305].
\end{equation}
The lower endpoint here is an upper bound for $\mu$ at endpoint $22$,
and the upper endpoint is a lower bound for $\mu$ at endpoint $21$.

Let $m_A,m_B$ be the exact rational center parameters at the endpoints
of the later subarc \eqref{eq:present-subarc}. Numerically,
\[
 m_A\simeq.2467344671137442,\qquad m_B\simeq.2469671436924761.
\]
At each endpoint the solution parameter differs from the corresponding
center parameter by at most $10^{-4}$. Thus the range of $\mu$ on the
subarc with six occupied outer squares contains
\begin{equation}\label{eq:present-image}
 [m_A+10^{-4},m_B-10^{-4}]
 \simeq[.24683446711374418,.24686714369247612].
\end{equation}
The interval $[.24684,.24686]$ lies in the interior of both
\eqref{eq:absent-image} and \eqref{eq:present-image}
(Table~\ref{tab:summary}). The intermediate value theorem gives a
solution on each subarc for every $\mu$ in that interval. At the outer
center $p=(25/2,0)$ the two solutions satisfy
\[
 \|u_{\rm present}-u_{\rm absent}\|_\infty
 \ge u_{\rm present}(p)-u_{\rm absent}(p)
 >0.4004784722-0.3402111824>0.06026.
\]

\begin{table}[htbp]
\centering\small
\input{tables/finite-certificate-summary.tex}
\caption{Bounds at $b=8/5$. The first three rows cover all $37$ charts.
For each subarc the left and right margins give the distances from
$0.24684$ and $0.24686$ to the respective ends of its guaranteed
$\mu$ interval.}\label{tab:summary}
\end{table}

\begin{proof}[Proof of Theorem~\ref{thm:main}]
Section~\ref{sec:application} joins the $37$ chart images by uniqueness.
Each is the continuous image of a closed bounded interval, so their union
$\mathcal C$ is compact and connected. It contains both folds with the
stated curvature signs. Lemmas~\ref{fg:fredholm} and \ref{fg:green}
give smoothness and weighted localization since $\mu>0$ throughout.
The uniform spatial estimates and Lemmas~\ref{fg:components}
and \ref{fg:nonradial} give the designated components and nonradiality.
Finally, \eqref{eq:absent-image} and \eqref{eq:present-image} bracket the
same interval. Theorem~\ref{fg:finite}, the pointwise separation above,
and $r=-\mu$ give the last assertion.
\end{proof}

\begin{corollary}[Persistence for nearby quadratic coefficients]
\label{cor:nearby-b}
For some $\delta>0$, the curve persists for every $|b-8/5|<\delta$.
Its seven core regions remain occupied throughout. For every $r\in I_r$
the curve contains a patch below threshold in all six
outer squares and another patch that occupies all six. Both folds
persist, with the same curvature signs. Their locations depend on $b$.
\end{corollary}
\begin{proof}
The common scalar constraint and local uniqueness at the joins give
one compact regular graph. Both folds are interior points of this graph
by the inclusions in Section~\ref{sec:application}.
All spatial inequalities, the positivity of $\mu$ and the endpoint
parameter brackets hold with strict uniform margins. In particular the
margins of the outer-present image relative to $[.24684,.24686]$ exceed $5.53\cdot10^{-6}$ and
$7.14\cdot10^{-6}$, respectively. The parameter implicit function theorem,
compactness and nondegenerate fold persistence apply as in
Corollary~\ref{fg:b-persistence}.
\end{proof}

%% file: figs-spatial.tex
\begin{figure}[htbp]
\centering
\includegraphics[width=\textwidth]{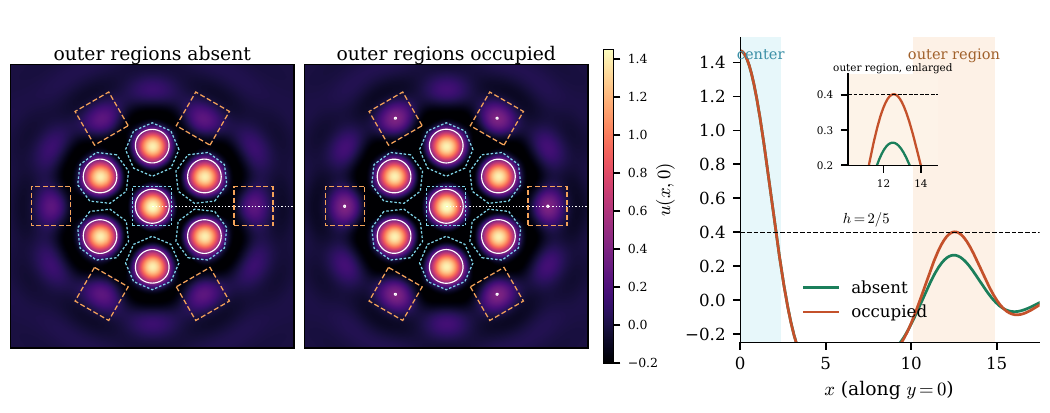}
\caption{Two approximate solutions at $r\approx-0.24685$ and $b=8/5$.
The white contour marks $u=2/5$. Cyan outlines the central square and
six inner octagons. Orange outlines the six outer squares. The profiles
at right follow the line $y=0$. In the inset, the higher profile rises
above threshold near the outer center $(25/2,0)$.}
\label{fig:configurations}
\end{figure}

\begin{figure}[htbp]
\centering
\includegraphics[width=.8\textwidth]{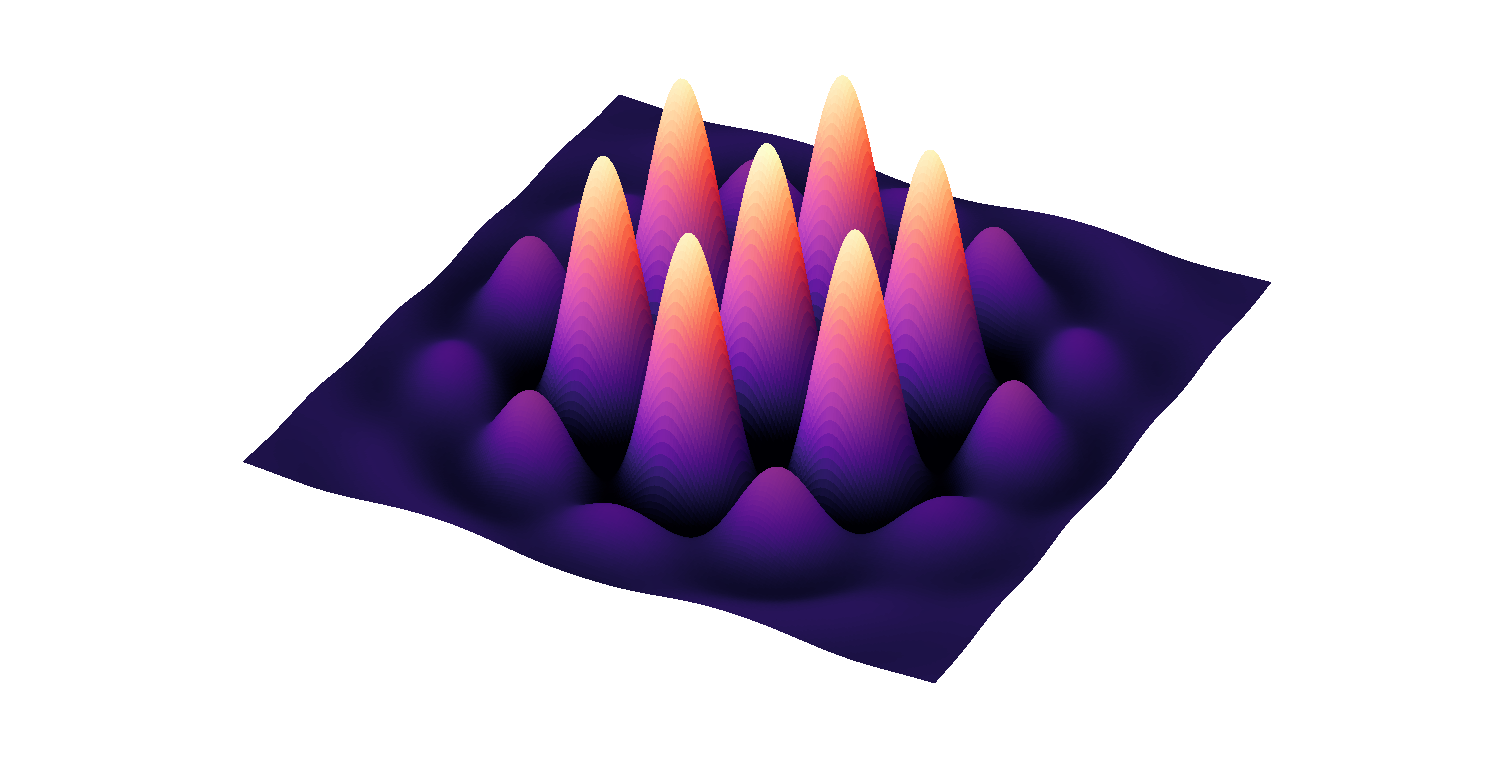}
\caption{Surface plot of the approximation with six occupied outer
squares in Figure~\ref{fig:configurations}. The six outer peaks are
lower than the peaks in the central cluster.}
\label{fig:surface}
\end{figure}

%% file: tables/finite-certificate-summary.tex
\begin{tabular}{>{\raggedright\arraybackslash}p{.39\linewidth}>{\raggedright\arraybackslash}p{.24\linewidth}>{\raggedright\arraybackslash}p{.27\linewidth}}
\toprule
Quantity & Bound & Location\\\midrule
Largest contraction $q$ & $<0.987459$ & Segment $19$\\
Smallest self-map margin $R-T(R)$ & $>2.1574\cdot10^{-8}$ & Segment $19$\\
Smallest lower bound on $\mu$ in a chart ball & $>0.241701$ & Segment $23$\\
$|\alpha|$, $|\beta|$ & $>6.17124$, $>0.12508$ & First fold\\
$|\alpha|$, $|\beta|$ & $>2.52998$, $>0.13769$ & Second fold\\
Outer absence margin $h-\sup_{K_0^{\rm out}}u$ & $>0.0597888$ & Segment $21$, whole square\\
Outer occupation margin $u(p)-h$ & $>0.0004784722$ & Outer center, terminal subarc\\
Left and right $\mu$ margins & $>5.5328\cdot10^{-6}$, $>7.1436\cdot10^{-6}$ & Occupied outer squares\\
Left and right $\mu$ margins & $>0.0028454$, $>0.0006437$ & Absent outer regions\\
$u_{\rm present}(p)-u_{\rm absent}(p)$ & $>0.06026$ & Outer center $p=(25/2,0)$\\
\bottomrule
\end{tabular}

%% file: reproduction.tex
\section{Arithmetic model and computations}\label{sec:reproduction}
\subsection{Arithmetic model}\label{sec:arithmetic}
We use exact integer convolution and rational arithmetic for the
polynomial coefficients, trace identities, restrictions in the
Bernstein basis, and final scalar inequalities. We enclose square roots
and trigonometric values in rational intervals.

For dense matrix operations and quadrature sums we use a priori error
bounds for binary64 arithmetic. These bounds assume rounding to
nearest, gradual underflow, no overflow, and the stated error bounds
for elementary functions. Each estimate specifies whether it permits
ordinary or fused multiply--add operations. The bounds account for
input conversion, subtraction and subnormal errors.
Theorem~\ref{thm:main} assumes that the implementation conforms to this model.

\subsection{Computations}
The archived certificates~\cite{FiniteGrowthData} contain the operator
bounds, fold enclosures and spatial estimates used in the proof.
From these data, exact rational arithmetic gives the contraction and
self-map inequalities \eqref{fg:radius} for the $29$ charts through
endpoint~$24$, the inclusions at their $28$ joins, and the inclusions
that place both folds on the curve. The same computation covers the eight
subsequent charts, the pointwise bounds, and the endpoint parameter
inequalities of Section~\ref{sec:spatial}.

%% file: tables/incoming-chart-summary.tex
\begin{longtable}{lrrr}\toprule
Segment & $R$ & Upper bound for $q$ & Upper bound for $T(R)$ \\
\midrule
\endfirsthead
\toprule
Segment & $R$ & Upper bound for $q$ & Upper bound for $T(R)$ \\
\midrule
\endhead
\bottomrule
\endfoot
0 & 0.00002 & 0.559218880579 & 0.000012887118 \\
1 & 0.00002 & 0.569141449416 & 0.000014446146 \\
2 & 0.00002 & 0.520345201131 & 0.000010935791 \\
3 & 0.00002 & 0.522467243854 & 0.000011176241 \\
4 & 0.00002 & 0.531961770297 & 0.000011286714 \\
5 & 0.00002 & 0.544780708104 & 0.000011603441 \\
6 & 0.00002 & 0.559282776749 & 0.000011994875 \\
7 & 0.00002 & 0.574805815502 & 0.000012422387 \\
8 & 0.00002 & 0.591099994684 & 0.000012883191 \\
9 & 0.00002 & 0.608114431065 & 0.000013378716 \\
10 & 0.00002 & 0.625907261049 & 0.000013913147 \\
11 & 0.00002 & 0.644598346527 & 0.000014492259 \\
12 & 0.00002 & 0.664876615176 & 0.000015133914 \\
13 & 0.00002 & 0.686807691726 & 0.000015843963 \\
14 & 0.00002 & 0.710638217434 & 0.000016632806 \\
15 & 0.00002 & 0.737033323967 & 0.000017520084 \\
16 & 0.00002 & 0.767064063047 & 0.000018534635 \\
17 & 0.00002 & 0.802571786274 & 0.000019721920 \\
18 & 0.00003 & 0.863394795284 & 0.000029713750 \\
19 & 0.000075 & 0.987458230349 & 0.000074978426 \\
20, left half & 0.000035 & 0.798421901979 & 0.000033755651 \\
20, right half & 0.000035 & 0.813476601916 & 0.000034381782 \\
21, left half & 0.00006 & 0.867241307818 & 0.000056591556 \\
21, right half & 0.00006 & 0.894115607447 & 0.000059004116 \\
22, quarter 1 & 0.00006 & 0.870274232776 & 0.000057485942 \\
22, quarter 2 & 0.00004 & 0.897912178077 & 0.000038953990 \\
22, quarter 3 & 0.00004 & 0.812115489682 & 0.000038892244 \\
22, quarter 4 & 0.0001 & 0.869039270375 & 0.000096208073 \\
23 & 0.0001 & 0.929987206752 & 0.000097056116 \\
\end{longtable}

%% file: main.bbl
\providecommand{\bysame}{\leavevmode\hbox to3em{\hrulefill}\thinspace}
\providecommand{\MR}{\relax\ifhmode\unskip\space\fi MR }
% \MRhref is called by the amsart/book/proc definition of \MR.
\providecommand{\MRhref}[2]{%
  \href{http://www.ams.org/mathscinet-getitem?mr=#1}{#2}
}
\providecommand{\href}[2]{#2}
\begin{thebibliography}{10}

\bibitem{Blanco2026}
Dominic Blanco, \emph{Proving periodic solutions and branches in the {2D Swift
  Hohenberg PDE} with hexagonal and triangular symmetry}, Journal of Dynamics
  and Differential Equations, 2026, \doi{10.1007/s10884-026-10546-7}.

\bibitem{BlancoCadiot2026}
Dominic Blanco and Matthieu Cadiot, \emph{Proving symmetry of localized
  solutions and application to dihedral patterns in the planar
  {Swift--Hohenberg} {PDE}}, SIAM Journal on Applied Dynamical Systems
  \textbf{25} (2026), no.~3, 1759--1807, \doi{10.1137/25M1798204}.

\bibitem{BlancoCadiotFassler2026}
Dominic Blanco, Matthieu Cadiot, and Daniel Fassler, \emph{Proving the
  existence of localized patterns and saddle node bifurcations in {1D}
  activator-inhibitor type models}, 2026,
  \href{https://arxiv.org/abs/2509.17099v3}{arXiv:2509.17099v3}.

\bibitem{Review2026}
Jason~J. Bramburger, Dan~J. Hill, and David J.~B. Lloyd, \emph{Localized
  patterns}, SIAM Review \textbf{68} (2026), no.~2, 217--292,
  \doi{10.1137/24M165658X}.

\bibitem{CadiotStability2025}
Matthieu Cadiot, \emph{Stability analysis for localized solutions in {PDEs} and
  nonlocal equations on $\mathbb{R}^m$}, 2025,
  \href{https://arxiv.org/abs/2505.03091v1}{arXiv:2505.03091v1}.

\bibitem{Cadiot2025}
Matthieu Cadiot, Jean-Philippe Lessard, and Jean-Christophe Nave,
  \emph{Stationary non-radial localized patterns in the planar
  {Swift--Hohenberg} {PDE}: Constructive proofs of existence}, Journal of
  Differential Equations \textbf{414} (2025), 555--608,
  \doi{10.1016/j.jde.2024.09.015}.

\bibitem{HilderJansen2026}
Bastian Hilder and Jonas Jansen, \emph{Slow-moving pattern interfaces in
  general directions for a two-dimensional {Swift--Hohenberg}-type equation},
  Calculus of Variations and Partial Differential Equations \textbf{65} (2026),
  263, \doi{10.1007/s00526-026-03366-6}.

\bibitem{HillBramburgerLloyd2023}
Dan~J. Hill, Jason~J. Bramburger, and David J.~B. Lloyd, \emph{Approximate
  localised dihedral patterns near a {Turing} instability}, Nonlinearity
  \textbf{36} (2023), no.~5, 2567--2630, \doi{10.1088/1361-6544/acc508}.

\bibitem{HillBramburgerLloyd2024}
\bysame, \emph{Dihedral rings of patterns emerging from a {Turing}
  bifurcation}, Nonlinearity \textbf{37} (2024), no.~3, 035015,
  \doi{10.1088/1361-6544/ad2221}.

\bibitem{HillLloyd2025}
Dan~J. Hill and David J.~B. Lloyd, \emph{Radial amplitude equations for fully
  localized planar patterns}, SIAM Journal on Applied Mathematics \textbf{84}
  (2024), no.~6, 2590--2611, \doi{10.1137/24M1644298}.

\bibitem{HillLloydTurner2026}
Dan~J. Hill, David J.~B. Lloyd, and Matthew~R. Turner, \emph{Global bifurcation
  of localised {2D} patterns emerging from spatial heterogeneity}, Nonlinearity
  \textbf{39} (2026), no.~8, 085006, \doi{10.1088/1361-6544/ae7fe4}.

\bibitem{Lloyd2008}
David J.~B. Lloyd, Bj{\"o}rn Sandstede, Daniele Avitabile, and Alan~R.
  Champneys, \emph{Localized hexagon patterns of the planar {Swift--Hohenberg}
  equation}, SIAM Journal on Applied Dynamical Systems \textbf{7} (2008),
  no.~3, 1049--1100, \doi{10.1137/070707622}.

\bibitem{BergHexRoll2015}
Jan~Bouwe van~den Berg, Andr{\'e}a Desch{\^e}nes, Jean-Philippe Lessard, and
  J.~D. Mireles~James, \emph{Stationary coexistence of hexagons and rolls via
  rigorous computations}, SIAM Journal on Applied Dynamical Systems \textbf{14}
  (2015), no.~2, 942--979, \doi{10.1137/140984506}.

\bibitem{Berg2025}
Jan~Bouwe van~den Berg, Gabriel~William Duchesne, and Jean-Philippe Lessard,
  \emph{From heteroclinic loops to homoclinic snaking in reversible systems:
  rigorous forcing through computer-assisted proofs}, SIAM Journal on Applied
  Dynamical Systems \textbf{25} (2026), no.~3, 2355--2400,
  \doi{10.1137/25M1781851}.

\bibitem{FiniteGrowthData}
Katherine Xie, Jie Wu, and Xiaohui Xie, \emph{Computational certificates for
  ``{Folding}, spatial growth and coexistence of localized hexagonal patches in
  the planar {Swift--Hohenberg} equation''}, Zenodo, 2026,
  \doi{10.5281/zenodo.24706416}.

\end{thebibliography}
